\documentclass[12pt, reqno]{amsart}

\usepackage{amssymb,amscd,amsthm, verbatim,amsmath,color,fancyhdr, mathrsfs}
\allowdisplaybreaks
\usepackage{cite}
\usepackage{setspace}
\usepackage{graphicx}
\usepackage{turnstile,cite}
\usepackage[plainpages=false,pdfpagelabels]{hyperref}
\usepackage{hyperref}
\usepackage{orcidlink}
\usepackage{enumitem}
\hypersetup{colorlinks,%
	citecolor=red,%
	filecolor=black,%
	linkcolor=blue,%
	urlcolor=blue
}
\usepackage[varg]{pxfonts}

\usepackage[letterpaper, left=2.5cm, right=2.5cm, top=2.5cm,
bottom=2.5cm,dvips]{geometry}

\newtheorem{theorem}{Theorem}[section]

\newtheorem{corollary}[theorem]{Corollary}

\theoremstyle{definition}
\newtheorem{definition}[theorem]{Definition}
\newtheorem{example}[theorem]{Example}
\newtheorem{remark}[theorem]{Remark}

\numberwithin{equation}{section}
\begin{document}
	\title{Fixed Point Results for Generalized Kannan and Chatterjea Type Mappings in $(\alpha,c)$-interpolative
		metric spaces}
	
	\author{Hezekiah Seun Adewinbi\orcidlink{0009-0003-0643-2146}}
	\address{Department of Mathematical Sciences, Kent State University,	Kent, OH, 44242, United States.}
	\email{hadewinb@kent.edu}

	\begin{abstract}
	This paper addresses an open problem posed by Banerjee et al. [A. Banerjee, P. Mondal, L. K. Dey, and W. Sintunavarat, Nonlinear Analysis: Modelling and Control 31 (2026), 1021–1041] concerning fixed point results for generalized Kannan type mappings in $(\alpha,c)$-interpolative metric spaces. We establish that if such a mapping has a fixed point, then it cannot admit a periodic point of prime period two. Furthermore, we introduce a generalized Chatterjea type contraction in complete $(\alpha,c)$-interpolative metric spaces and prove that it has a fixed point if and only if it has no periodic point of prime period two. We also show that such a mapping admits at most two fixed points. As part of our framework, we establish fixed point results for generalized Chatterjea-type mappings in $b$-metric spaces, extending the results of Sima et al. (2026) by enlarging the admissible range of the contractive coefficient and establishing a converse to their result.  Furthermore, we provide an example demonstrating that the generalized Chatterjea-type condition strictly extends the Chatterjea-type condition under the prescribed coefficient restriction. \\
		
		{\rm 2020} {\it Mathematics Subject Classification}: 47H10,  54H25
	\end{abstract}
	
	\maketitle
	\section{Introduction}

Fixed point theory constitutes a central area of nonlinear analysis and provides a fundamental framework for studying the existence and uniqueness of solutions to a wide variety of mathematical models. Since the pioneering contraction principle of Banach \cite{Banach}, numerous generalizations have been developed to overcome the limitations of the classical setting. These developments have mainly followed two directions: the introduction of more flexible contractive conditions, including those of Kannan and  Chatterjea \cite{Kannan,Chatterjea, Rhoades, BishtExtended, JleliSamet, Saleem, Patel, 	Proinov, Bisht2023, Wardowski}, and the extension of fixed point principles to generalized metric spaces such as $b$-metric spaces \cite{Bakhtin, Czerwik, Lu, Jleli, Chaib2026, Chifu, Ju, Kanwal, Sonam, MitrovicGeorge, Eroglu, Yadav, Makran, Chen, Shi, Petrusel, Abhishek, Joonaghany, Leyew, Adewinbi2026, Fatai2026}. These complementary approaches have substantially enlarged the applicability of fixed point methods in nonlinear analysis.
	
		In 2023, Petrov \cite{Petrov2023} introduced a new class of self-mappings defined through the contraction of triangle perimeters, thereby providing a three-point extension of the classical Banach contraction principle.  In 2024, Petrov and Bisht \cite{Petrov2024} introduced three-point analogues of Kannan contractions. Similar formulations for Chatterjea-type mappings were later established in \cite{pacurar,Bisht2024}; see also \cite{Bey,Cvetkovic2026, Cvetkovic2026b, Bisht} for further developments.
		
		In this direction, Gülyaz-Özyurt \cite{Gulyaz-Ozyurt} established an $\alpha$-$\psi_b$ fixed point theorem for mappings satisfying a triangle-perimeter contractive condition in complete $b$-metric spaces. In 2026, Sima et al.  \cite{Sima} developed three-point analogues of the Banach, Kannan, and Chatterjea fixed point theorems in $b$-metric space.  These studies demonstrate that three-point contractions exhibit properties that are fundamentally different from those of their classical counterparts, thereby opening a new direction in fixed point theory.
		
		Recently, Banerjee et al. \cite{Banerjee} introduced Banach- and Kannan-type mappings that contract the perimeter of triangles in interpolative metric spaces. In particular, they posed the following open problem concerning generalized Kannan-type mappings: Let $(X,d)$ be a complete $(\alpha,c)$-interpolative metric space with $|X|\geq 3$, and let $T:X\to X$ be a generalized Kannan-type mapping on $X$. If $T$ has a fixed point, must it necessarily have no periodic point of prime period two?
		
		Motivated by this problem, we answer the question affirmatively. We further introduce a generalized Chatterjea-type mapping in complete $(\alpha,c)$-interpolative metric spaces and establish a fixed point theorem for this class of mappings. Our results extend the corresponding fixed point theorem for generalized Chatterjea-type mappings in $b$-metric spaces, improve the admissible range of the contraction coefficient, and establish the converse.
	
	\section{Preliminaries}
	We begin by recalling some basic definitions and preliminary results that will be used throughout the paper.
	
	\begin{definition}[\cite{Kir}]
	Let $(X, d)$ be a $b$-metric space with $s \geq 1$. A self-mapping $T : X \to X$ is called a Chatterjea type contraction if there exists $\gamma \in \left[0, \frac{1}{2s}\right)$ such that
		$$
		d(Tx, Ty) \leq \gamma (d(x, Ty) + d(y, Tx) )$$
		for all $x, y \in X$.
	\end{definition}

		\begin{definition}[\cite{Petrov2023}]
		\label{perimeters}
		Let $(X,d)$ be a metric space with $|X|\geq 3$. We say that a self-mapping $T:X\to X$ is a \emph{mapping contracting perimeters of triangles} on $X$ if there exists $\alpha\in[0,1)$ such that
		\begin{equation}
			\label{Perimeter}
			d(Tx,Ty)+d(Ty,Tz)+d(Tz,Tx)
			\leq
			\alpha\bigl(d(x,y)+d(y,z)+d(z,x)\bigr)
		\end{equation}
		for all pairwise distinct points $x,y,z\in X$.
	\end{definition}
	
	\begin{definition}[\cite{Petrov2024}]
		Let $(X,d)$ be a metric space with $|X|\geq 3$. We say that a self-mapping $T:X\to X$ is a \emph{generalized Kannan-type mapping} on $X$ if there exists $\beta\in\left[0,\tfrac{2}{3}\right)$ such that
	\begin{equation}
		\label{Kannan}
		d(Tx, Ty) + d(Ty, Tz) + d(Tz, Tx) \leq \beta [d(x, Tx) + d(y, Ty) + d(z, Tz)]
	\end{equation}
		for all pairwise distinct points $x,y,z\in X$.
	\end{definition}
	
	\begin{definition}[\cite{pacurar,Bisht2024}]
		Let $(X,d)$ be a metric space with $|X|\geq 3$. We say that a self-mapping $T:X\to X$ is a \emph{generalized Chatterjea-type mapping} on $X$ if there exists $\gamma\in\left[0,\frac{1}{2}\right)$ such that
		\begin{equation}
			\begin{aligned} 	\label{DG-Chatterjea}
				d(Tx,Ty)+d(Ty,Tz)+d(Tz,Tx)
				\leq\;&
				\gamma\bigl(d(x,Ty)+d(x,Tz)+d(y,Tx)\\
				&+d(y,Tz)+d(z,Tx)+d(z,Ty)\bigr),
			\end{aligned}
		\end{equation}
		for all pairwise distinct points $x,y,z\in X$.
	\end{definition}
	
\begin{definition} [\cite{Karapinar2024}]
	Let $X$ be a nonempty set. A mapping $d : X \times X \to [0, \infty)$ is said to be an $(\alpha, c)$-interpolative metric if there exist $\alpha \in (0, 1)$ and $c \geq 0$ such that the following conditions holds for all $x, y, z \in X$:
\begin{itemize}
	\item[(a)] $d(x, y) = 0 \Leftrightarrow x = y$;
	\item[(b)] $d(x, y) = d(y, x)$;
	\item[(c)] $d(x, y) \leq d(x, z) + d(z, y) + c[(d(x, z))^\alpha (d(z, y))^{1-\alpha}]$.
\end{itemize}
A pair $(X, d)$ is called an $(\alpha, c)$-interpolative metric space.
\end{definition}

\begin{definition}[\cite{Karapinar2024}]
	Let $(X, d)$ be a $(\alpha, c)$-interpolative metric space and let $\{x_n\}$ be a sequence in $X$. We say that 
	
	\begin{enumerate}
		\item [(a)] 	$\{x_n\}$  converges to $x$ in $X$, if and only if, $d(x_n, x) \to 0$, as $n \to \infty$;
\item [(b)] $\{x_n\}$ is a Cauchy sequence in $X$ if and only if  $\displaystyle \lim_{n \to \infty} \sup\{d(x_n, x_m) : m > n\} = 0$;
\item [(c)] $(X, d)$ is a complete $(\alpha, c)$-interpolative metric space if every Cauchy sequence converges in $X$.
	\end{enumerate}
\end{definition}

\begin{remark}[\cite{Banerjee}]
	\label{remark}
	Every $(\alpha,c)$-interpolative metric space is a $b$-metric
	space with $s = 1 + c$. i.e. 
	\begin{equation*}
		d(x, y) \leq d(x, z) + d(z, y) + c[(d(x, z))^\alpha (d(z, y))^{1-\alpha}]\Rightarrow d(x, y) \leq s(d(x, z) + d(z, y)). 
	\end{equation*}
\end{remark}

\begin{definition}[\cite{Banerjee}]
	Let $(X, d)$ be an $(\alpha, c)$-interpolative metric space with $|X| \geq 3$. A mapping $T : X \to X$ is called a generalized Kannan-type mapping if there exists $\beta \in \bigg[0, \frac{c + 2}{3(c + 1)}\bigg)$ such that \eqref{Kannan} holds for every three pairwise distinct points $x, y, z \in X$.
\end{definition}

\begin{theorem}[\cite{Banerjee}]
	\label{Half}
	Let $(X, d)$ be a complete $(\alpha, c)$-interpolative metric space with $|X| \geq 3$, and let $T : X \to X$ be a generalized Kannan-type mapping. Then $T$ possesses a fixed point in $X$ if $T$ does not attain periodic points of prime period $2$. Moreover, the number of fixed points of $T$ is at most two.
\end{theorem}

\section{A Converse Result for Generalized Kannan-Type Mappings}
We provide a characterization of \cite[Theorem 2]{Banerjee} by establishing its converse.
\begin{theorem}
	\label{Converse}
	Let $(X, d)$ be a complete $(\alpha, c)$-interpolative metric space with $|X| \geq 3$, and let $T : X \to X$ be a generalized Kannan-type mapping.  If $T$ has a fixed point, then $T$ does not possess periodic points of prime period 2.
\end{theorem}

\begin{proof}
	Suppose that $T$ has a fixed point $a\in X$ and a periodic point
	$b\in X$ of prime period two. i.e. 
	$$T(a)=a,\quad T(b)=c,\quad T(c)=b.$$
with $b\neq c$. Since $a$ is a fixed point, we must have
$a\neq b$ and $a\neq c$. Thus, $a,b,c$ are pairwise distinct. Set
	$$p=d(a,b),\quad  q=d(a,c),\quad  r=d(b,c).$$
	Since $a,b,c$ are pairwise distinct, applying the contractive
	condition \eqref{Kannan} with $x=a,~y=b, ~z=c$, we obtain
	\begin{align*}
		d(Ta,Tb)+d(Tb,Tc)+d(Tc,Ta)
		&\leq
		\beta(d(a,Ta)+d(b,Tb)+d(c,Tc))\\
	d(a,c)+d(c,b)+d(b,a)
	&\leq \beta(d(b,c)+d(c,b)).
	\end{align*}
	Consequently,
	$	p+q+r\leq 2\beta r,$ and hence
\begin{equation}
	\label{p+qleq}
		p+q\leq (2\beta-1)r.	
\end{equation}
	On the other hand, the interpolative triangle inequality yields
	$$
	r=d(b,c)
	\leq d(b,a)+d(a,c)
	+c[d(b,a)]^\alpha[d(a,c)]^{1-\alpha}.
	$$
	Therefore,
\begin{equation}
	\label{r}
		r\leq p+q+cp^\alpha q^{1-\alpha}.
\end{equation}
	Since $p,q>0$ and $0<\alpha<1$, we have
	$$
	p^\alpha q^{1-\alpha}\leq \max\{p,q\}\leq p+q.
	$$
	It follows  from \eqref{r} that	
\begin{equation}
	\label{p+qgeq}
		r\leq (1+c)(p+q) \Leftrightarrow
	p+q\geq \frac{r}{1+c}.
\end{equation}
	Combining \eqref{p+qleq} and \eqref{p+qgeq}, we obtain
	$$
	\frac{r}{1+c}\leq (2\beta-1)r.
	$$
	Since $r>0$, we get 
	$$
	\beta\geq \frac{c+2}{2(c+1)}> \frac{c + 2}{3(c + 1)}.
	$$
This is a contradction to the assumption of the theorem that 
	$$
	\beta<\frac{c+2}{3(c+1)}.
	$$
	Thus, $T$ cannot have a fixed point and a periodic point of prime
	period two simultaneously.	Hence, $T$  has no periodic point of
	prime period two. 
\end{proof}

\begin{corollary}
	Let $(X, d)$ be a complete $(\alpha, c)$-interpolative metric space with $|X| \geq 3$, and let $T : X \to X$ be a generalized Kannan-type mapping. Then $T$ has a fixed point if and only if it does not attain periodic points of prime period $2$. Moreover, the number of fixed points of $T$ is at most two.
\end{corollary}
\begin{proof}
	The sufficiency follows from Theorem \ref{Half} and the
	necessity from Theorem \ref{Converse}.
\end{proof}
\section{Fixed Point Results for Generalized Chatterjea Type Mappings}

In this section, we establish fixed point results for generalized Chatterjea type mappings on complete $(\alpha,c)$-interpolative metric spaces

\begin{definition}
		\label{DGChatterjea}
	Let $(X,d)$ be a $(\alpha,c)$- interpolative metric space with $|X|\geq 3$. A mapping $T:X\to X$ is called a \textit{generalized Chatterjea type mapping} if there exists $\gamma\in\big[0,\frac{1}{2(c+1)}\big)$ such that \eqref{DG-Chatterjea} holds
		for all pairwise distinct $x,y,z\in X$.
\end{definition}

\begin{theorem}
	\label{ThmGenChaterjea}
	Let $(X, d)$ be a complete $(\alpha, c)$-interpolative metric space with $|X| \geq 3$, and let $T:X\to X$ be a generalized Chatterjea type mapping. Then $T$ has a fixed point if and only if it has no periodic point of prime period two. Moreover, $T$ has at most two fixed points.
\end{theorem}
\begin{proof}
	Suppose that $T$ has no periodic point of prime period $2$.
	Choose an arbitrary $x_0\in X$ and define the Picard sequence
	$\{x_n\}$ by $$
	x_{n}=Tx_{n-1},~n\geq 1.$$
	If $x_{n-1}=x_{n}$ for some $n\geq 1$, then $x_{n-1}$ is a
	fixed point of $T$, and the proof is complete. Hence, we
	may assume that $
	x_{n-1}\neq x_{n}$ for all $n\geq 1.$
	Moreover, since $T$ has no periodic point of prime period
	$2$, we have $
	x_{n-1}\neq x_{n+1},~n\geq 0.$ Consequently,
	$x_{n-1},x_{n},x_{n+1}$ are pairwise distinct. 
	Let $a_{n-1}=d(x_{n-1},x_{n})$ for each $n\geq 1$.  Next, put $x=x_{n-1}, y=x_{n}$ and $z=x_{n+1}$ in \eqref{DG-Chatterjea}, we obtain
	\begin{align*}
		d(x_n,x_{n+1})+d(x_{n+1},x_{n+2})+d(x_{n+2},x_n)&\leq \gamma(d(x_{n-1}, x_{n+1})+d(x_{n-1}, x_{n+2})+d(x_n,x_{n+2})+d(x_{n+1},x_n))\\
			a_n+a_{n+1}+d(x_{n+2},x_n)&\leq \gamma(d(x_{n-1}, x_{n+1})+d(x_{n-1}, x_{n+2})+d(x_n,x_{n+2})+a_n).
	\end{align*}
By Remark \ref{remark}, we have 
\begin{align*}
	a_n+a_{n+1}+d(x_{n+2},x_n)&\leq \gamma(s(a_{n-1}+a_{n})+s(a_{n-1}+d(x_n,x_{n+2}))+d(x_n,x_{n+2})+a_n)\\
	&\leq \gamma(s a_{n-1}+sa_n+sa_{n-1}+(s+1)d(x_n,x_{n+2})+a_n)\\
	&\leq \gamma(2s a_{n-1}+(s+1)a_n+(s+1)d(x_n,x_{n+2})).
\end{align*}
	Since $s+1\leq 2s$ for $s\geq 1$, then we have 
	\begin{eqnarray}
		a_n+a_{n+1}+d(x_{n+2},x_n)\leq 2s\gamma( a_{n-1}+a_n+d(x_n,x_{n+2}))
	\end{eqnarray}
	Rearranging, we obtain
	\begin{align*}
		a_n+a_{n+1}+(1-2s\gamma)d(x_n,x_{n+2})
		\leq 2s\gamma(a_{n-1}+a_n) .
	\end{align*}
	Since $1-2s\gamma>0$ and
	$d(x_n,x_{n+2})\geq 0$, it follows that
\begin{eqnarray}
		\label{p_n}
		a_n+a_{n+1}
	\leq 2s\gamma(a_{n-1}+a_n).
\end{eqnarray}
	It follows inductively that
	$$
	a_n+a_{n+1}
	\leq
	(2s\gamma)^n(a_0+a_1),
	~n\geq 0.
	$$
	Consequently,
	\begin{eqnarray}
		\lim_{n\to\infty}a_n=0.
		\label{C1}
	\end{eqnarray}

	Let 
	$
	p_n=a_n+a_{n+1},~ n\geq 0.$ Then, \eqref{p_n} gives 
	$
	0<p_n\leq 2s\gamma p_{n-1}<p_{n-1},
	~n\geq 1.$
	Thus, $\{p_n\}$ is strictly decreasing.
	Next, we show that the orbit points $\{x_n\}_{n\geq0}$ are pairwise distinct. Suppose, to the contrary, that $x_i=x_j$ for some integers $0\leq i<j$. If $j=i+1$, then $x_i=x_{i+1}=Tx_i$, contradicting our assumption that the orbit contains no fixed point. Hence, $j\geq i+2$. It follows that
	$
	x_{i+1}=x_{j+1} \text{ and } x_{i+2}=x_{j+2}.$
	Consequently,
	\begin{align*}
		p_i
		=a_i+a_{i+1}
		=d(x_i,x_{i+1})+d(x_{i+1},x_{i+2})
		=d(x_j,x_{j+1})+d(x_{j+1},x_{j+2})
		=a_j+a_{j+1}=p_j.
	\end{align*}
	This contradicts the fact that $\{p_n\}$ is strictly decreasing. Therefore, the orbit points are pairwise distinct.

	We now prove that $\{x_n\}$ is Cauchy. Suppose, to the contrary,
	then there exist $\varepsilon>0$ and sequences
	of integers $\{m_k\}$ and $\{n_k\}$ such that
	$m_k>n_k,~n_k\to\infty,$
	and
	\begin{eqnarray}
	D_k=	d(x_{m_k},x_{n_k})\geq\varepsilon
		\label{C2}
	\end{eqnarray}
	for every $k$. In view of \eqref{C1}, we may assume, after passing to
	a subsequence if necessary, that $m_k\geq n_k+2$ (since if $m_k=n_k+1$, then $d(x_{m_k},x_{n_k})=d(x_{n_k+1},x_{n_k})=a_{n_k}\to 0<\epsilon)$. 
	Since the orbit points are pairwise distinct, the three points
	$x_{m_k-1},~ x_{n_k-1},~ x_{n_k}$
	are pairwise distinct. Let $E_k=d(x_{n_k+1},x_{m_k})$. Substituting $x=x_{m_k-1}, y=  x_{n_k-1}$ and $z= x_{n_k}$ in \eqref{DG-Chatterjea},  we obtain
	\begin{align*}
		D_k
		+a_{n_k}
		+E_k
		\leq\gamma(
		d(x_{m_k-1},x_{n_k})
		+d(x_{m_k-1},x_{n_k+1})+d(x_{n_k-1},x_{m_k})
		+d(x_{n_k-1},x_{n_k+1})+D_k). 
	\end{align*}
By Remark \ref{remark}, we have 
	\begin{align*}
	D_k
	+a_{n_k}
	+E_k
&\leq \gamma(
	s(a_{m_k-1}+ D_k)
	+s(a_{m_k-1}+E_k)
	+s(a_{n_k-1}+D_k)
	+s(a_{n_k-1}+a_{n_k})+s(E_k+a_{n_k}))\\
	&\leq 2s\gamma(
	a_{m_k-1}+ d(x_{m_k},x_{n_k})
	+E_k+
	a_{n_k-1}+
	a_{n_k})
\end{align*}
	Rearranging, we obtain
	\begin{eqnarray*}
		(1-2s\gamma)(D_k+E_k+a_{n_k})\leq 2s\gamma(
		a_{m_k-1}+ a_{n_k-1}).
	\end{eqnarray*}
	Since $1-2s\gamma>0$ and 
	$E_k\geq 0$, we get
	\begin{align}
		\label{C5}
D_k
		\leq 
		\frac{2s\gamma}{(1-2s\gamma)}(
		a_{m_k-1}+ a_{n_k-1}).
	\end{align}
As $m_k,n_k\to\infty$, \eqref{C1} implies
	$
	a_{m_k-1}\to0,~
	a_{n_k-1}\to0,~
	a_{n_k}\to0.
	$
	It follows from \eqref{C5} that
	$$
	\lim_{k\to\infty}D_k=0.
	$$
	This contradicts \eqref{C2}. Hence $\{x_n\}$ is Cauchy. Since $X$ is complete, there exists $x^*\in X$ such that
	$x_n\to x^*.$ 
	
Since the orbit points $\{x_n\}$ are pairwise
distinct, the limit point $x^*$ can coincide with at most
one point of the orbit. Consequently, for all sufficiently
large $n$, the points $x^*,x_{n-1},x_n$ are pairwise
distinct. Applying \eqref{DG-Chatterjea} to this triple gives
	\begin{align*}
			d(Tx^*,x_n)+a_n+d(x_{n+1},x^*)
		\leq\gamma(d(x^*,x_{n})+d(x^*,x_{n+1})+d(x_{n-1},Tx^*)+d(x_{n-1},x_{n+1})+d(x_n,Tx^*))
	\end{align*}
Let $P_n=d(Tx^*, x_n)$. By Remark \ref{remark}, he inequality becomes
	
		\begin{align*}
		P_n+a_n+d(x_{n+1},x^*)
	&	\leq\gamma(d(x^*,x_{n})+d(x^*,x_{n+1})+s(a_{n-1}+P_n)+s(a_{n-1}+a_{n})+P_n)\\
	&	\leq\gamma(d(x^*,x_{n})+d(x^*,x_{n+1})+2sa_{n-1}+(s+1)P_n+sa_n).
	\end{align*}
Since $s+1\leq 2s$ for $s\geq 1$ and $1-2s\gamma>0$, moving the $P_n$-terms to the left-hand side yields
\begin{align*}
	(1-2s\gamma)	P_n+a_n+d(x_{n+1},x^*)\leq\gamma(d(x^*,x_{n})+d(x^*,x_{n+1})+2sa_{n-1}+sa_n).
\end{align*}
Taking limit as $n\to\infty$, we get
\begin{equation*}
	\lim_{n \to \infty}P_n=\lim_{n \to \infty}d(Tx^*,x_n)=0.
\end{equation*}
By Remark \ref{remark}, we have 
\begin{equation*}
	d(x^*,Tx^*)\leq s(d(x^*,x_n)+d(x_n,Tx^*)).
\end{equation*}
Taking limit as $n\to \infty$, we obtain $d(x^*,Tx^*)=0.$ Therefore, $x^*$ is a fixed point of $T$.

On the other hand, suppose $T$ has a fixed point $a\in X$ and  a periodic point $b \in X$ of prime period $2$. i.e. 
	$$Ta=a,\quad Tb=c, \quad Tc=b,$$
	where $b\neq c$. Since $a$ is a fixed point, we must also have
	$a\neq b$ and $a\neq c$. Thus, $a,b,c$ are pairwise distinct.
Put $x=a, ~y=b,~z=c$ in \eqref{DG-Chatterjea}, we obtain
	\begin{align*}
		d(a,c)+d(c,b)+d(b,a)\leq \gamma(
		d(a,c)+d(a,b)+d(b,a)
		+d(b,b)+d(c,a)+d(c,c)).
	\end{align*}
	Since $d(b,b)=d(c,c)=0$ and $d(c,a)=d(a,c)$, it follows that
	$$
	d(a,c)+d(c,b)+d(b,a)
	\leq 2\gamma(d(a,c)+d(a,b)).$$
Since $d(c,b)>0$, we have
	$$
d(a,c)+d(a,b)<d(a,c)+d(c,b)+d(b,a)\leq2\gamma(d(a,c)+d(a,b)).$$
	Consequently,
	$\gamma>\frac{1}{2}$
	which is a contradiction to the hypothesis $\gamma<\frac12$.
	Therefore, $T$ cannot have a periodic point of prime period
	$2$ whenever it has a fixed point.
	
	Next, we show that $T$ has at most two fixed points. Suppose
	that $T$ has three distinct fixed points $a,b,c\in X$. i.e. 
	$$Ta=a,\quad Tb=b, \quad Tc=c.$$
Put $x=a, ~y=b,~z=c$ in \eqref{DG-Chatterjea}, we obtain
	\begin{align*}
		d(a,b)+d(b,c)+d(c,a)&\leq \gamma(
		d(a,b)+d(a,c)+d(b,a)
		+d(b,c)+d(c,a)+d(c,b))\\
		&\leq 2\gamma(d(a,b)+d(b,c)+d(c,a)).
	\end{align*}
	Since $a,b,c$ are distinct, the sum on both sides is
	strictly positive. Hence,
	$1\leq 2\gamma,$
	which contradicts $\gamma<\frac12$. Therefore, $T$ has at most two fixed points.
\end{proof}

	\begin{example}
		Let $X=[0,2]$ and define $d:X\times X\to[0,\infty)$ by
		\[
		d(x,y)=|x-y|^2,\qquad x,y\in X.
		\]
		Then $(X,d)$ is complete $(\frac12,2)$-interpolative metric space. 
		Define $T:X\to X$ by
		$$
		T(x)=
		\begin{cases}
			\displaystyle\frac54, & x=0,\\[2mm]
			1, & x\neq 0.
		\end{cases}$$ 
		We now verify that $T$ satisfies the generalized
		Chatterjea-type contractive condition. Since the condition is symmetric in
		the three variables, it suffices to consider pairwise
		distinct $x,y,z\in X$.
		
			If $x,y,z$ are all nonzero, then
		$Tx=Ty=Tz=1$, and consequently,
		\[
		d(Tx,Ty)+d(Ty,Tz)+d(Tz,Tx)=0.
		\]
		Thus, the contractive condition \eqref{DG-Chatterjea} is trivially satisfied.
		
		Suppose now that one of the three points is zero.
		Without loss of generality, let $x=0$, where
		$y,z\in X\setminus\{0\}$ and $y\neq z$. Then
		\begin{align*}
			&d(Tx,Ty)+d(Ty,Tz)+d(Tz,Tx)
			=d\left(\frac54,1\right)+d(1,1)
			+d\left(1,\frac54\right)
			=\frac18.
		\end{align*}
		On the other hand,
		\begin{align*}
			&d(x,Ty)+d(x,Tz)+d(y,Tx)
		+d(y,Tz)+d(z,Tx)+d(z,Ty)\\&=2+\left|y-\frac54\right|^2+|y-1|^2
			+\left|z-\frac54\right|^2+|z-1|^2
			\geq 2.
		\end{align*}
		Therefore, $T$ satisfies \eqref{DG-Chatterjea} with
		$\gamma=\frac{1}{16}<\frac{1}{2(1+c)}=\frac16.$  Finally, we show that $T$ has no periodic point of prime
		period two. Indeed, for every $x\in X$, we have
		$
		T^2(x)=T(Tx)=1.$
		Consequently,
		$$
		T^2(x)=x \quad\Longleftrightarrow\quad x=1.
		$$
		Thus, $T$ has no periodic point of prime period two. By Theorem \ref{ThmGenChaterjea}, $T$ have at most two fixed points. Clearly, $T(1)=1.$
	\end{example}
\begin{corollary}
	\label{corChaterjea}
	Let $(X,d)$ be a complete $b$-metric space with $|X| \geq 3$, and let the mapping $T : X \to X$ satisfy that there exists $\lambda \in [0, \frac{1}{2s})$ such that for all distinct $x,y,z\in X$, the inequality \eqref{DG-Chatterjea} holds. 
Then $T$ has a fixed point if and only if it has no periodic point of prime period two. Moreover, $T$ has at most two fixed points.
\end{corollary}

\begin{remark}
Corollary \ref{corChaterjea} improves \cite[Corollary 3]{Sima} by relaxing the admissible range of the contraction coefficient from $\gamma\in\big[0,\frac{1}{3s-1}\big)$ to $\gamma\in\big[0,\frac{1}{2s}\big)$.  Furthermore, it establishes the converse, thereby providing a complete characterization of fixed point existence.
\end{remark}

\begin{example}
	Let $X=\{a,b,c\}$ and define $d:X\times X\to[0,\infty)$ by
	\[
	d(x,y)=
	\begin{cases}
		0, & x=y,\\
		4, & \{x,y\}=\{a,c\},\\
		1, & \text{otherwise}.
	\end{cases}
	\]
	Then $(X,d)$ is a complete $b$-metric space with coefficient
	$s=2$.
	Define $T:X\to X$ by
	$$
	T(a)=b,\qquad T(b)=c,\qquad T(c)=c.$$
	We show that $T$ satisfies the generalized Chatterjea type
	contractive condition with $\gamma=\frac15$. Since $X$ contains
	exactly three points, it suffices to verify \eqref{DG-Chatterjea} for
	the triple $(a,b,c)$. Then, the left hand side is 2 and the right hand side is 10. Thus $\gamma=\frac{1}{5}$.
	The same inequality holds for every permutation of the
	triple $(a,b,c)$. Moreover,
	$$
	\gamma=\frac15<\frac{1}{2s}=\frac14.$$
	Thus, $T$ satisfies the generalized Chatterjea type
	contractive condition.
	
	On the other hand, $T$ does not satisfy the 
	Chatterjea type contractive condition with any coefficient
	$\alpha\in[0,\frac{1}{2s})$. Indeed, taking $x=b$ and $y=a$,
	such a condition would imply
	\begin{align*}
		d(Tb,Ta)
		&\leq \alpha\bigl(d(b,Ta)+d(a,Tb)\bigr),\\
		1&\leq 4\alpha,
	\end{align*}
	which requires $\alpha\geq\frac14$, contradicting
	$\alpha<\frac14$.
	Therefore, this example shows that the generalized
	Chatterjea type contractive condition is
	strictly more general than the Chatterjea type
	condition under the coefficient restriction
	$\alpha<\frac{1}{2s}$.
\end{example}

\section{Conclusion}
In this paper, we investigated fixed point properties of generalized Kannan-type and Chatterjea type mappings in complete $(\alpha,c)$-interpolative metric spaces. First, we established the converse of a fixed point result for generalized Kannan-type mappings by proving that the existence of a fixed point precludes periodic points of prime period two. Together with the previously established existence result, this provides a necessary and sufficient condition for the existence of fixed points in this setting. We then introduced a generalized Chatterjea type contractive condition. We established that a mapping satisfying this condition has a fixed point if and only if it has no periodic point of prime period two. We also proved that such a mapping can have at most two fixed points. Furthermore, we derived corresponding results in complete $b$-metric spaces and compared the admissible range of the contractive coefficient with that obtained in the existing literature. Finally, the examples illustrate the applicability of the proposed contractive condition, including its ability to accommodate discontinuous mappings and its strict generalization of the Chatterjea-type condition under the prescribed coefficient restriction.

\end{document}